\documentclass[11pt,leqno]{article}
\usepackage[margin=1in]{geometry} 
\usepackage{amssymb,amsfonts,amsmath,bbm,mathrsfs,stmaryrd,mathtools}
\usepackage{xcolor}
\usepackage{url}

\usepackage{graphicx}

\usepackage{accents}

\usepackage{extarrows}

\usepackage[shortlabels]{enumitem}
\usepackage{tensor}

\usepackage{xr}
\usepackage[T1]{fontenc}
\usepackage[utf8]{inputenc}

\usepackage[colorlinks,
linkcolor=black!75!red,
citecolor=blue,
pdftitle={},
pdfproducer={pdfLaTeX},
pdfpagemode=None,
bookmarksopen=true,
bookmarksnumbered=true,
backref=page]{hyperref}

\usepackage{tikz}
\usetikzlibrary{arrows,calc,decorations.pathreplacing,decorations.markings,decorations.shapes,intersections,shapes.geometric,through,fit,shapes.symbols,positioning,decorations.pathmorphing}

\makeatletter
\newlength\zig@L
\newlength\zig@La
\newlength\zig@Lb

\newcommand{\xzigrightarrow}[2][]{%
  \mathrel{%
    \settowidth{\zig@La}{$\scriptstyle #2$}%
    \settowidth{\zig@Lb}{$\scriptstyle #1$}%
    \zig@L=\zig@La\relax
    \ifdim\zig@Lb>\zig@L \zig@L=\zig@Lb\fi
    \advance\zig@L by 2.2em\relax
    \tikz[baseline=-0.65ex]{%
      \draw[->,
            line cap=round,
            decorate,
            decoration={zigzag,segment length=4pt,amplitude=1.1pt}]%
        (0,0) -- (\zig@L,0)
        node[midway,above=2pt] {$\scriptstyle #2$}%
        \if\relax\detokenize{#1}\relax\else
          node[midway,below=2pt] {$\scriptstyle #1$}%
        \fi
      ;
    }%
  }%
}
\makeatother

\makeatletter
\newcommand{\squigjoin}{1mu} 

\def\sqleft@{\sim}                    
\def\sqmid@{\sim\mkern-\squigjoin}    

\def\rightsquigarrowfill@{%
  \arrowfill@{\sqleft@}{\sqmid@}{\mkern-4mu\succ}%
}

\newcommand{\xrightsquigarrow}[2][]{%
  \ext@arrow 0359\rightsquigarrowfill@{#1}{#2}%
}
\makeatother

\makeatletter
\newcommand*\circled[1]{\tikz[baseline=(char.base)]{
    \node[shape=circle, draw, inner sep=0pt, 
    minimum height={\f@size},] (char) {\vphantom{WAH1g}#1};}}
\makeatother

\makeatletter
\DeclareRobustCommand\widecheck[1]{{\mathpalette\@widecheck{#1}}}
\def\@widecheck#1#2{%
    \setbox\z@\hbox{\m@th$#1#2$}%
    \setbox\tw@\hbox{\m@th$#1%
       \widehat{%
          \vrule\@width\z@\@height\ht\z@
          \vrule\@height\z@\@width\wd\z@}$}%
    \dp\tw@-\ht\z@
    \@tempdima\ht\z@ \advance\@tempdima2\ht\tw@ \divide\@tempdima\thr@@
    \setbox\tw@\hbox{%
       \raise\@tempdima\hbox{\scalebox{1}[-1]{\lower\@tempdima\box
\tw@}}}%
    {\ooalign{\box\tw@ \cr \box\z@}}}
\makeatother

\usepackage{braket}

\usepackage[amsmath,thmmarks,hyperref]{ntheorem}
\usepackage{cleveref}

\newcommand\nthalias[1]{\AddToHook{env/#1/begin}{\crefalias{lemma}{#1}}}

\nthalias{definition}
\nthalias{example}
\nthalias{examples}
\nthalias{remark}
\nthalias{remarks}
\nthalias{convention}
\nthalias{notation}
\nthalias{construction}
\nthalias{sketch}
\nthalias{theoremN}
\nthalias{propositionN}
\nthalias{corollaryN}
\nthalias{lemma}
\nthalias{proposition}
\nthalias{corollary}
\nthalias{theorem}
\nthalias{conjecture}
\nthalias{question}
\nthalias{assumption}

\creflabelformat{enumi}{#2#1#3}

\crefname{section}{Section}{Sections}
\crefformat{section}{#2Section~#1#3} 
\Crefformat{section}{#2Section~#1#3} 

\crefname{subsection}{\S}{\S\S}
\AtBeginDocument{%
  \crefformat{subsection}{#2\S#1#3}%
  \Crefformat{subsection}{#2\S#1#3}%
}

\crefname{subsubsection}{\S}{\S\S}
\AtBeginDocument{%
  \crefformat{subsubsection}{#2\S#1#3}%
  \Crefformat{subsubsection}{#2\S#1#3}%
}

\theoremstyle{plain}

\newtheorem{lemma}{Lemma}[section]

\newtheorem{theorem}[lemma]{Theorem}

\theoremstyle{plain}
\theoremnumbering{Alph}

\theoremstyle{plain}
\theorembodyfont{\upshape}
\theoremsymbol{\ensuremath{\blacklozenge}}

\newtheorem{example}[lemma]{Example}

\newtheorem{remark}[lemma]{Remark}
\newtheorem{remarks}[lemma]{Remarks}

\crefname{definition}{definition}{definitions}
\crefformat{definition}{#2definition~#1#3} 
\Crefformat{definition}{#2Definition~#1#3} 

\crefname{ex}{example}{examples}
\crefformat{example}{#2example~#1#3} 
\Crefformat{example}{#2Example~#1#3} 

\crefname{exs}{example}{examples}
\crefformat{examples}{#2example~#1#3} 
\Crefformat{examples}{#2Example~#1#3} 

\crefname{remark}{remark}{remarks}
\crefformat{remark}{#2remark~#1#3} 
\Crefformat{remark}{#2Remark~#1#3} 

\crefname{remarks}{remark}{remarks}
\crefformat{remarks}{#2remark~#1#3} 
\Crefformat{remarks}{#2Remark~#1#3} 

\crefname{convention}{convention}{conventions}
\crefformat{convention}{#2convention~#1#3} 
\Crefformat{convention}{#2Convention~#1#3} 

\crefname{notation}{notation}{notations}
\crefformat{notation}{#2notation~#1#3} 
\Crefformat{notation}{#2Notation~#1#3} 

\crefname{table}{table}{tables}
\crefformat{table}{#2table~#1#3} 
\Crefformat{table}{#2Table~#1#3}

\crefname{lemma}{lemma}{lemmas}
\crefformat{lemma}{#2lemma~#1#3} 
\Crefformat{lemma}{#2Lemma~#1#3} 

\crefname{proposition}{proposition}{propositions}
\crefformat{proposition}{#2proposition~#1#3} 
\Crefformat{proposition}{#2Proposition~#1#3} 

\crefname{propositionN}{proposition}{propositions}
\crefformat{propositionN}{#2proposition~#1#3} 
\Crefformat{propositionN}{#2Proposition~#1#3} 

\crefname{corollary}{corollary}{corollaries}
\crefformat{corollary}{#2corollary~#1#3} 
\Crefformat{corollary}{#2Corollary~#1#3} 

\crefname{corollaryN}{corollary}{corollaries}
\crefformat{corollaryN}{#2corollary~#1#3} 
\Crefformat{corollaryN}{#2Corollary~#1#3} 

\crefname{theorem}{theorem}{theorems}
\crefformat{theorem}{#2theorem~#1#3} 
\Crefformat{theorem}{#2Theorem~#1#3} 

\crefname{theoremN}{theorem}{theorems}
\crefformat{theoremN}{#2theorem~#1#3} 
\Crefformat{theoremN}{#2Theorem~#1#3} 

\crefname{enumi}{}{}
\crefformat{enumi}{#2#1#3}
\Crefformat{enumi}{#2#1#3}

\crefname{assumption}{assumption}{Assumptions}
\crefformat{assumption}{#2assumption~#1#3} 
\Crefformat{assumption}{#2Assumption~#1#3} 

\crefname{construction}{construction}{Constructions}
\crefformat{construction}{#2construction~#1#3} 
\Crefformat{construction}{#2Construction~#1#3} 

\crefname{sketch}{sketch}{Sketches}
\crefformat{sketch}{#2sketch~#1#3} 
\Crefformat{sketch}{#2Sketch~#1#3} 

\crefname{question}{question}{Questions}
\crefformat{question}{#2question~#1#3} 
\Crefformat{question}{#2Question~#1#3} 

\crefname{equation}{}{}
\crefformat{equation}{(#2#1#3)} 
\Crefformat{equation}{(#2#1#3)}

\numberwithin{equation}{section}

\theoremstyle{nonumberplain}
\theoremsymbol{\ensuremath{\blacksquare}}

\newtheorem{proof}{Proof}
\newcommand\pf[1]{\newtheorem{#1}{Proof of \Cref{#1}}}

\newcommand\bC{{\mathbb C}}

\newcommand\bG{{\mathbb G}}

\newcommand\bP{{\mathbb P}}

\newcommand\bR{{\mathbb R}}

\newcommand\bZ{{\mathbb Z}}

\newcommand\cE{{\mathcal E}}

\newcommand\cH{{\mathcal H}}

\DeclareMathOperator{\id}{id}

\DeclareMathOperator{\End}{\mathrm{End}}

\DeclareMathOperator{\im}{\mathrm{im}}

\newcommand{\qedhere}{\mbox{}\hfill\ensuremath{\blacksquare}}

\newcommand{\comment}[1]{}

\newcommand{\xrightarrowdbl}[2][]{%
  \xrightarrow[#1]{#2}\mathrel{\mkern-14mu}\rightarrow
}

\title{Rigid Hilbert bundles and modules}
\author{Alexandru Chirvasitu}

\begin{document}

\date{}

\newcommand{\Addresses}{{
  \bigskip
  \footnotesize

  \textsc{Department of Mathematics, University at Buffalo}
  \par\nopagebreak
  \textsc{Buffalo, NY 14260-2900, USA}  
  \par\nopagebreak
  \textit{E-mail address}: \texttt{achirvas@buffalo.edu}

}}

\maketitle

\begin{abstract}
  We prove that for a locally compact Hausdorff $X$ (1) the dagger-dualizable Hilbert $C_0(X)$-modules are precisely those of infinity-vanishing sections $\Gamma_0(p)$ of bounded-rank, locally trivial Hilbert bundles $p:\mathcal{E}\to X$, and (2) the orthogonal summands of free finite-rank Hilbert $C_0(X)$-modules are the $\Gamma_0(p)$ as before, meeting the additional requirement of finite numerability. This corrects a result in the literature asserting the mutual equivalence of the various dualizability properties under a paracompactness assumption, while also removing that hypothesis in the process.  
\end{abstract}

\noindent \emph{Key words:
  Hilbert bundle;
  Hilbert module;
  dagger category;
  dualizable;
  finite type;
  finitely presented;
  locally compact;
  monoidal category
}

\vspace{.5cm}

\noindent{MSC 2020: 46L08; 18M05; 18M10; 46M20; 54D20; 55R10
  
  
}


\section*{Introduction}

The note is concerned with the interaction between several types of bundle-like structure, based throughout over locally compact Hausdorff spaces $X$: there are
\begin{itemize}[wide]
\item the \emph{(continuous) fields of Hilbert spaces} of \cite[Definition 2.9]{gbvf_ncg}, or what \cite{dg_ban-bdl} would refer to as a \emph{full (F) Hilbert bundle}: open surjections $\cH\xrightarrowdbl{\pi} X$ with Hilbert-space fibers $\cH_x:=\pi^{-1}x$ so that
  \begin{itemize}[wide]
  \item the algebraic operations on the fibers are continuous in the guessable sense;
  \item as is the norm function;
  \item the sets
    \begin{equation*}
      \left\{v\in \cH\ :\ \pi v\in U\ \wedge\ \|v\|<\varepsilon\right\}
      ,\quad U\text{a neighborhood of }x\in X
      ,\quad \varepsilon>0
    \end{equation*}
    constitute a local base at $0_x\in \cH_x$ for every $x\in X$;
  \item and every $v\in \cH_x$ is the image of a local continuous section defined around $x\in X$;
  \end{itemize}

\item what (somewhat confusingly, terminology-wise) \cite[Definition 4.1]{MR3828898} calls \emph{Hilbert bundles}, meaning the above plus a local triviality-and-finite-rank requirement, further qualified as \emph{finite} when of globally bounded rank;
  
\item and finally, \emph{Hilbert modules} \cite[Definition 15.1.5]{wo} over the $C^*$-algebra $C_0(X)$ of infinity-vanishing complex-valued continuous functions.  
\end{itemize}

The main motivator and literature anchor for the sequel is \cite[Theorem 5.5]{MR3828898}, asserting (under an additional paracompactness assumption on $X$) the mutual equivalence of several manifestations of \emph{dualizability} in the monoidal-categorical sense:
\begin{enumerate}[(a),wide]
\item a Hilbert $C_0(X)$-module $E$'s having a \emph{left dual} \cite[Definition 2.10.1]{egno}, with the additional property that evaluation and coevaluation are mutually adjoint up to transposing tensorands (shorthand: $E$ has a \emph{dagger dual}); 

\item $E$'s realizability $E\cong \Gamma_0(p)$ as the space of infinity-vanishing sections for a finite Hilbert bundle $\cH\xrightarrowdbl{p}X$;

\item and $E$'s being what \cite[Definition 5.1]{MR3828898} refers to as \emph{finitely presented projective}: the image of a projection on some $C_0(X)^n$, $n\in \bZ_{\ge 0}$.  
\end{enumerate}

That that mutual equivalence cannot hold as stated over otherwise very well behaved non-compact, locally compact spaces (e.g. $\sigma$-compact and metrizable) is not difficult to see: \Cref{ex:dlzbl.not.fpp} confirms this, while \Cref{res:how.wrng}\Cref{item:res:how.wrng:wrng.pf.wrng.cncl} identifies a gap in the attempted proof of the invalid implication. The following result seeks to clarify the precise relationship between the various types of dualizability. 

\begin{theorem}\label{th:hlb.bdl.dlzbl.conds}
  Let $X$ be a locally compact $T_2$ space, and consider the following conditions on a Hilbert $C_0(X)$-module $E$.
  \begin{enumerate}[(a),wide]
  \item\label{item:th:hlb.bdl.dlzbl.conds:dlzbl} $E$ is dagger-dualizable as a Hilbert $C_0(X)$-module.    
  \item\label{item:th:hlb.bdl.dlzbl.conds:gamma} $E\cong \Gamma_0(p)$ for a finite Hilbert bundle $\cE\xrightarrowdbl{p}X$.
  \item\label{item:th:hlb.bdl.dlzbl.conds:fpp} $E$ is finitely presented projective in the sense of \cite[Definition 5.1]{MR3828898}.
  \end{enumerate}
  We have
  \begin{equation*}
    \text{\Cref{item:th:hlb.bdl.dlzbl.conds:fpp}}
    \xRightarrow{\quad}
    \text{\Cref{item:th:hlb.bdl.dlzbl.conds:dlzbl}}
    \xLeftrightarrow{\quad}
    \text{\Cref{item:th:hlb.bdl.dlzbl.conds:gamma}},
  \end{equation*}
  in the sharp sense that the unclaimed implications are invalid in the stated generality.  
\end{theorem}

As to \Cref{item:th:hlb.bdl.dlzbl.conds:fpp}, it too has a \Cref{item:th:hlb.bdl.dlzbl.conds:gamma}-style characterization that will make the distinction plain: paracompactness assumed, \Cref{item:th:hlb.bdl.dlzbl.conds:gamma} $\Rightarrow$ \Cref{item:th:hlb.bdl.dlzbl.conds:fpp} assuming the hypothetical bundle is \emph{of finite type} \cite[\S 14.2]{td_alg-top}: trivializable over a finite cover. \Cref{th:ft.dlzbl} proves a slightly stronger version of this remark. 

In addition to the above, the paper gathers in \Cref{se:hr.earlier} a few ancillary observations concerning \cite[\S 4]{MR3828898}, where a few oversights propagate to the later material cited above.   

\subsection*{Acknowledgments}

The text and proofs were supplied entirely by the author, who assumes responsibility for the outcome. OpenAI's ChatGPT provided referee-style correctness audits and literature searches. This interaction uncovered errors and prior relevant work and occasionally indirectly suggested directions the investigation might follow. 


\section{Flavors of Hilbert dualizability}\label{se:dlzbl}

We will assume the various caveats to \cite[\S\S 4]{MR3828898} addressed essentially along the lines of \Cref{se:hr.earlier} below, including the boundedness constraint in \cite[Definition 4.6]{MR3828898}. The ``dagger'' terminology employed in \Cref{th:hlb.bdl.dlzbl.conds}'s \Cref{item:th:hlb.bdl.dlzbl.conds:dlzbl} refers to the \emph{dagger categories} of \cite[Definition 2.32]{hv_cat-qtm_2019}: equipped with a contravariant involutive self-equivalence identical on objects. For the Hilbert-module/bundle categories of interest here the dagger structure is always understood to consist of taking adjoints.  

\pf{th:hlb.bdl.dlzbl.conds}
\begin{th:hlb.bdl.dlzbl.conds}
  \begin{enumerate}[label={},wide]
  \item\textbf{\Cref{item:th:hlb.bdl.dlzbl.conds:dlzbl} $\Rightarrow$ \Cref{item:th:hlb.bdl.dlzbl.conds:gamma}:} The original proof of \cite[Theorem 5.5, (a) $\Rightarrow$ (b)]{MR3828898} seems to hold.

  \item\textbf{\Cref{item:th:hlb.bdl.dlzbl.conds:gamma} $\Rightarrow$ \Cref{item:th:hlb.bdl.dlzbl.conds:dlzbl}:} Immediate via (the valid version of) \cite[Theorem 4.8]{MR3828898}, given that the hypothesis ensures $p$ is a bounded-rank vector bundle and thus dualizable. 
    
  \item\textbf{\Cref{item:th:hlb.bdl.dlzbl.conds:fpp} $\Rightarrow$ \Cref{item:th:hlb.bdl.dlzbl.conds:gamma}:} The hypothesis makes $E$ a summand of $C_0(X)^n$ via a self-adjoint split idempotent $P$. As $C_0(X)\cong \Gamma_0(\mathbf{1})$ ($\mathbf{1}$ being the trivial Hilbert bundle), the category equivalence in \cite[Theorem 2.6]{dg_ban-bdl} between (F) Hilbert bundles over compact $K$ and Hilbert $C(K)$-modules matches $P$ against a self-adjoint idempotent on $\mathbf{1}^n|_{K}$, uniquely determined over compact $K\subseteq X$. That uniqueness ensures that said idempotent extends globally (to an abusively denoted $P$ again), hence the realization
    \begin{equation*}
      E\cong \Gamma_0(p)
      ,\quad
      \cE\xrightarrowdbl{\quad p\quad}X
      :=
      \text{image of }
      P\circlearrowright
      \left(\mathbf{1}^n\xrightarrowdbl{\quad p\quad}X\right).
    \end{equation*}

  \item\textbf{Sharpness:} \Cref{ex:dlzbl.not.fpp} shows that \Cref{item:th:hlb.bdl.dlzbl.conds:dlzbl} need not imply \Cref{item:th:hlb.bdl.dlzbl.conds:fpp}. Given the equivalence \Cref{item:th:hlb.bdl.dlzbl.conds:dlzbl} $\iff$ \Cref{item:th:hlb.bdl.dlzbl.conds:gamma}, this suffices; for good measure and added robustness, the same example confirms (\Cref{re:gamma.not.fpp}) the irreversibility of \Cref{item:th:hlb.bdl.dlzbl.conds:fpp} $\Rightarrow$ \Cref{item:th:hlb.bdl.dlzbl.conds:gamma}.  \qedhere
  \end{enumerate}
\end{th:hlb.bdl.dlzbl.conds}

\begin{remarks}\label{res:how.wrng}
  \begin{enumerate}[(1),wide]
  \item\label{item:res:how.wrng:wrng.pf.corr.cncl} While \Cref{th:hlb.bdl.dlzbl.conds}\Cref{item:th:hlb.bdl.dlzbl.conds:fpp} \emph{does} imply \Cref{item:th:hlb.bdl.dlzbl.conds:dlzbl}, the proof offered as a portion of \cite[Theorem 5.5]{MR3828898}'s cannot function: it would imply, were it correct, that all vector bundles on a compact Hausdorff space are self-dual. That this is not the case is immediate; in fact, \emph{every} non-trivial vector bundle on a compact Riemann surface is a counterexample:
    \begin{itemize}[wide]
    \item all such are classified precisely by their ranks and degrees, i.e. Chern classes (e.g. \cite[p. 2, Proposition]{MR1423157});
    \item so that non-triviality, in context, is equivalent to the non-vanishing of that degree; the dual having the opposite-sign degree, self-duality fails. 
    \end{itemize}
    The referenced proof's last sentence asserts, on paraphrasing, that a self-duality coevaluation map for a free bundle composed with a split embedding of the target bundle therein witnesses duality for that summand. As the counterexamples referred to above show, this is not the case. Indeed, that assertion ultimately relies on the claimed identity (again, transferred to the bundle setting)
    \begin{equation}\label{eq:trnc.self.dual}
      \left(\id\otimes P\right)\circ\zeta
      =
      \left(P\otimes \id\right)\circ\zeta
      ,\quad
      \begin{gathered}
        P^2=P\in \End(\text{trivial bundle }\mathbf{1}^{\oplus m})\\
        \im P=\text{embedded bundle }V\le \mathbf{1}^{\oplus m}\\
        \mathbf{1}
        \xrightarrow[\quad \text{self-duality coevaluation}\quad]{\quad\zeta\quad}
        \mathbf{1}^{\oplus m}\otimes \mathbf{1}^{\oplus m}
      \end{gathered}
    \end{equation}
    That that identity cannot hold is easily seen; once more, every non-trivial vector bundle on a compact Riemann surface furnishes a counterexample. Indeed:
    \begin{itemize}[wide]
    \item Compose both sides of \Cref{eq:trnc.self.dual} with $\id\otimes P$, so that the left-hand side is unaltered while the right-hand side converts to $P^{\otimes 2}\circ \zeta$.
    \item The LHS, regarded as a bundle of (transposed) bilinear forms, now has the theoretically maximal rank of $\mathrm{rank}~V$ globally; on the other hand, the non-triviality of $V$ ensures that rank drops over a non-empty locus.  
    \end{itemize}

  \item\label{item:res:how.wrng:wrng.pf.wrng.cncl} The paracompactness required by \cite[Theorem 5.5]{MR3828898}, as noted there, was only employed in \Cref{item:th:hlb.bdl.dlzbl.conds:gamma} $\Rightarrow$ \Cref{item:th:hlb.bdl.dlzbl.conds:fpp} (and is not needed in \Cref{th:hlb.bdl.dlzbl.conds}). While \Cref{ex:dlzbl.not.fpp} shows that that implication does not hold (even over metrizable base spaces), it might be worthwhile to also note that the gap in the attempted proof seems to reside in aggregating local coisometries into a global one via partitions of unity: convex combinations of coisometries need not be again coisometric.
  \end{enumerate}  
\end{remarks}

\begin{example}\label{ex:dlzbl.not.fpp}
  \Cref{th:hlb.bdl.dlzbl.conds}'s \Cref{item:th:hlb.bdl.dlzbl.conds:dlzbl} need not imply f.p. projectivity (i.e. \Cref{item:th:hlb.bdl.dlzbl.conds:fpp}): it suffices to take
  \begin{itemize}[wide]
  \item $X:=\bigsqcup_{n\ge 1} X_n$ for compact $T_2$ $X_n$;
  \item with $E_n:=E|_{X_n}$ a line bundle requiring open covers of $X_n$ by at least $f(n)\xrightarrow[n\to\infty]{\;}\infty$ members to trivialize.
  \end{itemize}
  This will ensure that the aggregate $E$ is not of \emph{finite type} \cite[\S 14.2]{td_alg-top}, a condition necessary for f.p. projectivity. For a concrete choice, set
  \begin{equation*}
    X_n:=\bC\bP^n\quad\left(\text{complex projective $n$-space}\right)
    ,\quad
    E|_{X_n}:=\text{tautological line bundle}. 
  \end{equation*}
  \cite[Corollary 2.5.4]{at_k_1967} ensures that one requires at least an $n$-member cover to trivialize the bundle. 
\end{example}

\begin{remark}\label{re:gamma.not.fpp}
  Note that the selfsame \Cref{ex:dlzbl.not.fpp} serves also to prove that \Cref{item:th:hlb.bdl.dlzbl.conds:gamma} does not imply \Cref{item:th:hlb.bdl.dlzbl.conds:fpp} (so the attempted proof of that implication in \cite[Theorem 5.5]{MR3828898} cannot hold, regardless of the actual gap).
\end{remark}

To state the result alluded to in the Introduction, providing a bundle-theoretic manifestation of \Cref{th:hlb.bdl.dlzbl.conds}'s \Cref{item:th:hlb.bdl.dlzbl.conds:fpp}, recall \cite[\S 13.1]{td_alg-top} that an open cover is \emph{numerable} when it admits a subordinate partition of unity.

\begin{theorem}\label{th:ft.dlzbl}
  The following conditions on a Hilbert $C_0(X)$-module $E$ for a locally compact $T_2$ space $X$ are equivalent.
  \begin{enumerate}[(a),wide]
  \item\label{item:th:ft.dlzbl:gamma} $E\cong \Gamma_0(p)$ for a finite Hilbert bundle $\cE\xrightarrowdbl{p}X$ trivializable over a finite numerable open cover.
  \item\label{item:th:ft.dlzbl:fpp} $E$ is finitely presented projective in the sense of \cite[Definition 5.1]{MR3828898}.
  \end{enumerate}
\end{theorem}
\begin{proof}
  The correspondence is familiar enough (e.g. \cite[Proposition 14.5.2]{td_alg-top}), here with the requisite super-added Hilbert/dagger layer. 
  
  \begin{enumerate}[label={},wide]

  \item\textbf{\Cref{item:th:ft.dlzbl:fpp} $\Rightarrow$ \Cref{item:th:ft.dlzbl:gamma}:} Retain the notation of \Cref{th:hlb.bdl.dlzbl.conds}'s \Cref{item:th:hlb.bdl.dlzbl.conds:fpp} $\Rightarrow$ \Cref{item:th:hlb.bdl.dlzbl.conds:gamma} implication. The embedding
    \begin{equation*}
      \left(\cE\xrightarrowdbl{\quad p\quad}X\right)
      \le
      \left(X\times \bC^n\xrightarrowdbl{\quad\text{$1^{st}$ projection}\quad}X\right)
    \end{equation*}
    further composes with the projection onto the fiber $\bC^n$ to produce a \emph{Gauss map} \cite[Chapter 3, Definition 5.1]{hus_fib} for $p$, isometric along each fiber. Decomposing $X=\bigsqcup X_i$ into the finitely many clopen loci of rank constancy, this yields a realization of $p$ as a pullback along a map
    \begin{equation*}
      X=\bigsqcup_i X_i
      \xrightarrow{\quad f\quad}
      \bigsqcup_i \bG(\mathrm{rank}~p|_{X_i},\ \bC^n)
    \end{equation*}
    of the disjoint union of tautological bundles over the respective Grassmannians of $\left(\mathrm{rank}~p|_{X_i}\right)$-planes in $\bC^n$. All such tautological bundles having the requisite finiteness properties (which in turn pullbacks preserve), we are done. 
    
  \item\textbf{\Cref{item:th:ft.dlzbl:gamma} $\Rightarrow$ \Cref{item:th:ft.dlzbl:fpp}:} The preceding argument can effectively be reversed:
    \begin{itemize}[wide]
    \item Gauss maps $p^{-1}U_j\to \bC^{n_j}$ (isometric along each fiber) exist over the individual members of a finitely numerable trivializing cover.

    \item A partition of unity can be used to produce a single such map to a finite-dimensional Hilbert space $Z:=\bigoplus_j \bC^{n_j}$.

    \item This realizes $p$ as a pullback of the disjoint union
      \begin{equation*}
        \cH
        \xrightarrow{\quad q\quad}
        \bG
        :=
        \bigsqcup_i \bG(d_i,Z)
      \end{equation*}
      of tautological bundles $q_i$ over Grassmannians $\bG(d_i, Z)$.

    \item Whereupon the respective orthogonal-complement bundles $q_i^{\perp}$ aggregate to a $q^{\perp}$ with $q\oplus q^{\perp}\cong \bG\times Z$ (trivial $Z$-fiber Hilbert bundle). 
    \end{itemize}
    This suffices: being orthogonally complemented in a trivial Hilbert bundle pulls back along $X\xrightarrow{f} \bG$, so that $\Gamma_0(p)\oplus \Gamma_0(f^* q^{\perp})\cong C_0(X)^{\dim Z}$. 
  \end{enumerate}
\end{proof}

\section{Remarks on \cite{MR3828898}}\label{hlb.mod.dlzbl}\label{se:hr.earlier}

\cite[\S\S 4 and 5]{MR3828898} appear to me to contain several gaps that are perhaps worth examining, for future reference to whatever portion of the results do turn out to be valid: it should in any case be beneficial to delineate between the statements that are affected by the potential issues noted below and those that are not. 

\subsection{\cite[Definition 4.6 and Proposition 4.7]{MR3828898}}

One problem that will resurface in subsequent results is the omission of global \emph{boundedness} in the definition in question: assuming the paper's framework of bundles over a single base space $X$ with bundle maps understood to induce the identity thereon, the very construction of the functor

\begin{equation*}
  \mathrm{FieldHilb}^{\mathrm{bd}}_X
  \xrightarrow{\quad\Gamma_0\quad}
  \mathrm{Hilb}^{\mathrm{bd}}_{C_0(X)}
\end{equation*}
assumes that composition with bundle maps preserves vanishing at $\infty$. This is not so, generally, without that boundedness assumption.

\begin{example}\label{ex:n.prsv.infty.vanish}
  The self-map of the trivial rank-1 bundle over $\bR_{>0}$ that scales by $t$ along the $t$-fiber, $t\in \bR_{>0}$ meets the requirements for a bundle map in the sense of \cite[Definition 4.6]{MR3828898} precisely as presented, but will not, generally, send $\infty$-vanishing sections to such. 
\end{example}

Simply requiring boundedness in \cite[Definition 4.6]{MR3828898} appears to fix matters to at least the extent of restoring the validity of \cite[Proposition 4.7]{MR3828898}.

\subsection{\cite[Theorem 4.8]{MR3828898}: fullness}

There seem to be a few problems that persist even assuming boundedness restored in \cite[Definition 4.6]{MR3828898} (so the proof as a whole is apparently somewhat more brittle than that of \cite[Proposition 4.7]{MR3828898}).

\begin{enumerate}[(1),wide]
\item Sections $s_x\in \Gamma_0(p)$ splitting $p$ over $t\in X$ are constructed in the faithfulness portion of the proof, which does seem to simply carry over once the boundedness patch is in place. This does make for a well-defined
  \begin{equation}\label{eq:g.2.f}
    E\ni x
    \xmapsto{\quad g\quad}
    g(x):=f(s_x)(p(x))
    \in E'
  \end{equation}
  once that choice has been made, whereupon one can choose to proceed in several ways:
  \begin{itemize}[wide]
  \item One might attempt to show that the construction of $g$ is independent of the choice of $s_x$ in the earlier faithfulness branch; this is so, and not difficult to prove (\Cref{le:ind.sx}).

  \item Barring this, some other justification is in order for such compatibility assertions as are made implicitly or explicitly in unfolding the argument. One example is
    \begin{equation*}
      f(s_x+s_y)(p(x)=p(y))
      =
      f(s_{x+y})(p(x)),
    \end{equation*}
    asserted but nowhere verified. Verification does have some substance to it, absent the independence of $s_x$ mentioned in the preceding item. 
  \end{itemize}
  
\item\label{item:bk.bdd} Separately, and coming back full circle to boundedness, once that constraint has been acknowledged the attempted construction for $g$ must ensure that constraint obtains for $g$. The selfsame $g$ independence of $s_{\bullet}$ referenced above will ensure this: \cite[Definition 4.6]{MR3828898}-boundedness taken for granted, one can always substitute for $s_x$ in
  \begin{equation*}
    g(x):=f(s_x)(p(x))
  \end{equation*}
  an $s'_x$ having the same $p(x)$-germ as $s_x$ and with $\|s'_x\|\le (1+\varepsilon)\|x\|+K$ for a globally fixed $\varepsilon,K>0$. The boundedness of $f$ then ensures that of $g$. The point being made here, though, is that such an argument (or an alternative) is not present in the proof.
\end{enumerate}

\begin{lemma}\label{le:ind.sx}
  In the context of \cite[Theorem 4.8]{MR3828898}'s faithfulness proof, \Cref{eq:g.2.f} depends only on $x$ and not on the particular choice of $p(x)$-splitting section $s_x$. 
\end{lemma}
\begin{proof}
  This amounts to showing that $x=0\in p^{-1}(t)$ implies $f(s_x)(p(x)=t)=0$. Indeed: by $C_0(X)$-linearity, one can multiply $s_x$ in \Cref{eq:g.2.f} by arbitrary (``bump'') compactly supported functions equal to $1$ locally around $t=p(x)$ without altering the right-hand side. Choosing those bump functions' supports sufficiently small, the assumed boundedness of $f$ norm-bounds that right-hand side within $[0,\varepsilon]$ for arbitrary $\varepsilon>0$. 
\end{proof}

\begin{remark}
  Note that \Cref{item:bk.bdd} above in fact only uses \Cref{eq:g.2.f}'s being well defined on germs around $p(x)$. 
\end{remark}

\Cref{le:ind.sx} appears to resolve the types of problems noted here, reinstating the theorem's fullness arm. 

\subsection{\cite[Theorem 4.8]{MR3828898}: essential surjectivity}

This portion of the proof appears to be valid modulo a handful of purely routine observations (with the boundedness patch applied to \cite[Definition 4.6]{MR3828898}).

\begin{itemize}[wide]
\item The unique weakest topology referred to in the first essential-surjectivity paragraph is of course understood in the context of ranging over topologies that achieve the desired outcome of realizing the Hilbert module $H$ as a space of sections in $\Gamma_0(p)$.

\item The proof's last paragraph contains a small, but somewhat unfortunate typo: $s_x$ should be indexed by $x\in H$, not $x\in X$.

\item The closing $\varepsilon$ estimate is slightly glib, apparently making use of properties of the objects introduced not explicitly requested (or noted on). Minor modifications will remedy the matter:
  \begin{itemize}[wide]
  \item select the $s$ and $\varepsilon$ as described;
  \item then $x\in H$ with $\|s_x(t)-s(t)\|<\varepsilon$ over $K$;
  \item then note that for a sufficiently small compact neighborhood $K'\supseteq K$ a Urysohn-afforded $X\xrightarrow{f}[0,1]$ sending $K\to 1$ and vanishing off $K'$ will ensure that $\|f(t)s_x(t)-f(t)s(t)\|<2\varepsilon$ globally.
  \end{itemize}
\end{itemize}

\addcontentsline{toc}{section}{References}

\begin{thebibliography}{10}

\bibitem{at_k_1967}
M.~F. Atiyah.
\newblock {\em {$K$}-theory}.
\newblock W. A. Benjamin, Inc., New York-Amsterdam, 1967.
\newblock Lecture notes by D. W. Anderson.

\bibitem{dg_ban-bdl}
M.~J. Dupr{\'e} and R.~M. Gillette.
\newblock {\em Banach bundles, {Banach} modules and automorphisms of
  {{\(C^*\)}}-algebras}, volume~92 of {\em Res. Notes Math., San Franc.}
\newblock Pitman Publishing, London, 1983.

\bibitem{egno}
P.~Etingof, S.~Gelaki, D.~Nikshych, and V.~Ostrik.
\newblock {\em Tensor categories}, volume 205 of {\em Mathematical Surveys and
  Monographs}.
\newblock American Mathematical Society, Providence, RI, 2015.

\bibitem{gbvf_ncg}
Jos{\'e}~M. Gracia-Bond{\'{\i}}a, Joseph~C. V{\'a}rilly, and H{\'e}ctor
  Figueroa.
\newblock {\em Elements of noncommutative geometry}.
\newblock Boston, MA: Birkh{\"a}user, 2001.

\bibitem{MR3828898}
Chris Heunen and Manuel~L. Reyes.
\newblock Frobenius structures over {H}ilbert {${\rm C}^*$}-modules.
\newblock {\em Comm. Math. Phys.}, 361(2):787--824, 2018.

\bibitem{hv_cat-qtm_2019}
Chris Heunen and Jamie Vicary.
\newblock {\em Categories for quantum theory}, volume~28 of {\em Oxford
  Graduate Texts in Mathematics}.
\newblock Oxford University Press, Oxford, 2019.
\newblock An introduction.

\bibitem{hus_fib}
Dale Husemoller.
\newblock {\em Fibre bundles}, volume~20 of {\em Graduate Texts in
  Mathematics}.
\newblock Springer-Verlag, New York, third edition, 1994.

\bibitem{MR1423157}
Michael Thaddeus.
\newblock An introduction to the topology of the moduli space of stable bundles
  on a {R}iemann surface.
\newblock In {\em Geometry and physics ({A}arhus, 1995)}, volume 184 of {\em
  Lecture Notes in Pure and Appl. Math.}, pages 71--99. Dekker, New York, 1997.

\bibitem{td_alg-top}
Tammo tom Dieck.
\newblock {\em Algebraic topology}.
\newblock EMS Textb. Math. Z{\"u}rich: European Mathematical Society (EMS),
  2008.

\bibitem{wo}
N.~E. Wegge-Olsen.
\newblock {\em {$K$}-theory and {$C^*$}-algebras}.
\newblock Oxford Science Publications. The Clarendon Press, Oxford University
  Press, New York, 1993.
\newblock A friendly approach.

\end{thebibliography}

\def\polhk#1{\setbox0=\hbox{#1}{\ooalign{\hidewidth
  \lower1.5ex\hbox{`}\hidewidth\crcr\unhbox0}}}


\Addresses

\end{document}